\documentclass[12pt,reqno]{amsart}
\usepackage{amsmath,amsthm}
\usepackage{amssymb}
\usepackage[english]{babel}
\usepackage{times}
\usepackage[margin=1.2in]{geometry}
\usepackage{mathrsfs}
\usepackage{comment}

\usepackage{graphicx}
\usepackage{tikz}
\usetikzlibrary{automata,positioning}

\newcommand{{\rr}}{\mathcal{R}}

\newtheorem{thm}{Theorem}[section]

\newtheorem{lem}[thm]{Lemma}
\newtheorem{prop}[thm]{Proposition}

\newtheorem{rem}[thm]{Remark}
\newtheorem{deff}[thm]{Definition}

\newcommand{\pf}{\noindent\textbf{Proof.}$\ $}
\newcommand{\zb}{$\hfill\Box$}
\allowdisplaybreaks

\makeatletter\@addtoreset{equation}{section} \makeatother

\begin{document}

\title[Classification of spectral dynamical maps for $(3,2)$-automata]{Classification of spectral dynamical maps for $(3,2)$-automata}

\author[H. Liu]{Hongyi Liu}
\footnotemark[1]
\address{Hongyi Liu: School of Mathematics, Southeast University,
Nanjing, Jiangsu 211189, China.} \email{hongyiliu@seu.edu.cn}

\author[W. He]{Wei He}
\footnotemark[1]
\address{Wei He (corresponding author): School of Mathematics, Southeast University,
Nanjing, Jiangsu 211189, China.} \email{hewei@seu.edu.cn}

\begin{abstract}

	We classify spectral dynamical maps induced by Schur complements of Koopman pencils for three-state automata over a two-letter alphabet. We restrict to the non-degenerate automata, whose states induce pairwise distinct automorphisms and the associated maps have no identically vanishing coordinate. An equivalence relation on the $5832$ automata reduces the problem to $92$ representatives. We obtain exactly seven maps that are pairwise non-conjugate by coordinate permutations, including five that, to the best of our knowledge, are new in this setting. Among the $92$ representatives, $17$ admit exactly one map, one admits exactly two, and $74$ admit none. All seven maps preserve the corresponding projective spectrum. Under each of the four quadratic maps, the preimage of the spectrum equals the spectrum itself. Under each of the three cubic maps, the preimage strictly contains the spectrum and equals its union with a common exceptional set. \\

	
	

\end{abstract}

\maketitle

\section{Introduction}
Let $\mathcal{B}$ be a complex unital Banach algebra. For a tuple $B=(B_0,B_1,\ldots,B_n)$ of elements in $\mathcal{B}$ and $z=(z_0,z_1,\ldots,z_n)\in\mathbb C^{n+1}$, let $B(z)=z_0B_0+z_1B_1+\cdots+z_nB_n$ be the associated multiparameter pencil. The \emph{projective spectrum} of $B$, introduced by Yang \cite{Ya1}, is defined as
\begin{align*}
	P(B)=\{z\in\mathbb C^{n+1}:B(z)\text{ is not invertible in }\mathcal{B}\}.
\end{align*}
Its complement $P^c(B)=\mathbb C^{n+1}\setminus P(B)$ is called the \emph{projective resolvent set}. 
Since invertibility is unchanged when $B(z)$ is multiplied by a nonzero scalar, these sets descend naturally to the projective space $\mathbb P^n$. 

A finite generating set $\{g_1,\ldots,g_n\}$ for a group $G$ and a unitary representation $\pi$ of $G$ on a complex Hilbert space determine the operator tuple $G_\pi=(I,\pi(g_1),\ldots,\pi(g_n))$. Its projective spectrum reflects properties of both the group and the representation. When $\pi$ is finite-dimensional, $P(G_\pi)$ is the zero set of the characteristic polynomial $\det G_\pi(z)$. A classical instance is the group determinant studied by Dedekind and Frobenius \cite{Cu,De,Fr}. For more recent work on these polynomials and spectra, see \cite{HY,LW,Ya3}.

Self-similar groups generated by automata form an important class of finitely generated groups. 
Their actions on rooted trees give recursive formulas for the associated operator pencils. In some cases, these recursions induce a rational map on the parameter space whose iterates yield information about the spectrum. 
The study of this connection between the dynamics of the map and the spectrum of the pencil is often called \emph{spectral dynamics} \cite{GoY}.
Examples and related spectral problems have been studied for the Grigorchuk group, the lamplighter group, the Hanoi Towers group, and the Basilica group, among others. See \cite{BDGL,BGJRT,DGL,GNP,GN,GNS1,GNS2,GSi,GSu,GZ,LH,ZYL} and the references therein.

Two examples arise from $(3,2)$-automata, that is, automata with three states over a two-letter alphabet. For the infinite dihedral group, Yang and his collaborators studied the tuple formed by the Koopman images of the chosen generators. Using the recursion for its pencil and a Schur complement argument, they obtained a homogeneous polynomial map on $\mathbb C^3$ \cite{GoY,GrY,Ya2,Ya3}.
An analogous construction yields such a map for the Basilica group \cite{LH}. In each case, the map sends the projective spectrum of the corresponding tuple into itself.

Passing from $\mathbb C^3$ to $\mathbb P^2$, one sees that in each case the Julia sets of the induced maps are also related to the projective spectra of the tuples. For the infinite dihedral group, Yang and his collaborators showed that the Julia set of the renormalization map coincides with the projective spectrum \cite{GoY,GrY,Ya2,Ya3}. For the Basilica group, Liu and He identified a substantial subset common to the Julia set and the projective spectrum \cite{LH}.

These connections motivate a classification problem. For which $(3,2)$-automata does a Schur complement of the pencil formed from the three Koopman state operators induce a polynomial map preserving the projective spectrum of the tuple? Such maps, if any, are referred to as \emph{spectral dynamical maps}. We work on $\mathbb C^3$, where the polynomial maps and all their iterates are defined everywhere. This allows us to study spectral invariance independently of the indeterminacy sets. Note that what we use in the pencil are the Koopman images of the state generators themselves. This choice distinguishes our setting from symmetric constructions studied by Grigorchuk and his collaborators, in which a generator and its inverse can enter the pencil together as a single operator \cite{BDGL,DGL,GN,GNS1,GNS2,GSi,GSu,GZ}.


We impose two non-degenerate conditions. First, the three states must induce pairwise distinct automorphisms, since two states inducing the same automorphism enter the pencil only through the sum of their parameters. Second, no coordinate polynomial of the induced map may vanish identically. If one did, every orbit would lie in the same coordinate plane from the first iterate onward. Our classification and the nonexistence results below are subject to these two conditions.

Under these conditions, we obtain a complete classification. Up to conjugacy by coordinate permutations and multiplication by a nonzero constant, the seven maps $F_1,\ldots,F_7$ exhaust all possibilities. The maps $F_1$ and $F_7$ recover, up to conjugacy by coordinate permutations, the maps previously studied for the Basilica group \cite{LH} and the infinite dihedral group \cite{GoY,GrY,Ya2,Ya3}, respectively. To the best of our knowledge, $F_2,\ldots,F_6$ are new in this setting. For each map, we also determine the preimage of the corresponding projective spectrum.

In Section~\ref{Pre_equ}, we define the Koopman operator tuple of a $(3,2)$-automaton and make precise what it means for a Schur complement to induce a spectral dynamical map. Bondarenko et al.\ showed that the $5832$ labeled $(3,2)$-automata generate at most $122$ groups up to isomorphism \cite{BGK1,BGK2,BGK3}. Automata generating isomorphic groups can nevertheless admit different spectral dynamical maps. We therefore introduce an equivalence relation on the automata which preserves their maps up to conjugacy by coordinate permutations. The automata whose states induce pairwise distinct automorphisms form $92$ equivalence classes. We choose one representative from each class.

In Section~\ref{sec_cons_sdm}, we construct the seven maps and show that $18$ of the $92$ representative tuples admit at least one of them. Of these, $17$ admit exactly one of the seven maps, and the tuple associated with automaton $932$ admits two, $F_6$ and $F_7$. The maps $F_1,\ldots,F_4$ are quadratic, and $F_5,F_6,F_7$ are cubic. For any tuple admitting one of these maps, the preimage of its projective spectrum under that map equals the spectrum itself in the quadratic case. In the cubic case, the preimage strictly contains the spectrum and consists of the spectrum together with the common exceptional set $E=\{(z_0,z_1,z_2)\in\mathbb C^3:z_1^2=z_2^2\}$.

In Section~\ref{sec_no_sdm}, we study the restrictions of the state operators and the Schur complements to finite-dimensional invariant subspaces of the Koopman representation. Using these restrictions and explicit operator identities, we show that none of the remaining $74$ tuples admits a spectral dynamical map. For the $18$ tuples treated in Section~\ref{sec_cons_sdm}, the same argument rules out additional maps up to nonzero scalar multiplication. This completes the classification.

Section~\ref{con_fur} summarizes the results and discusses directions for further research.

\section{Preliminaries and equivalence classes of automata}\label{Pre_equ}
In this section, we first fix notation for $(3,2)$-automata and define the Koopman operator tuple associated with the three states of each automaton. We then specify when a Schur complement of the corresponding pencil induces a spectral dynamical map. To reduce the classification to a set of representatives, we introduce an equivalence relation on these automata and show that equivalent automata admit the same spectral dynamical maps up to conjugacy by coordinate permutations.

Let $\mathcal{A}$ be a $(3,2)$-automaton with three states $\{\mathbf{a},\mathbf{b},\mathbf{c}\}$ over a two-letter alphabet $\{0,1\}$, and $T$ be the regular rooted binary tree over $\{0,1\}$. 
Each of these states induces an automorphism of $T$, which we still denote by $\mathbf{a}$, $\mathbf{b}$, or $\mathbf{c}$. 
Let $\sigma$ be the permutation swapping $0$, $1$ and $0w$, $1v$ be vertices of $T$. The automorphisms $\mathbf{a}$, $\mathbf{b}$ and $\mathbf{c}$ are of the form
\begin{align*}
		&\mathbf{a}(0w)=\sigma^{s_a}(0)\mathbf{a}_0(w),&\mathbf{a}(1v)=\sigma^{s_a}(1)\mathbf{a}_1(v),\\
		&\mathbf{b}(0w)=\sigma^{s_b}(0)\mathbf{b}_0(w),&\mathbf{b}(1v)=\sigma^{s_b}(1)\mathbf{b}_1(v),\\	
		&\mathbf{c}(0w)=\sigma^{s_c}(0)\mathbf{c}_0(w),&\mathbf{c}(1v)=\sigma^{s_c}(1)\mathbf{c}_1(v),
\end{align*} 
for some $s_a,s_b,s_c\in\{0,1\}$ and $\mathbf{a}_i,\mathbf{b}_i,\mathbf{c}_i\in\{\mathbf{a},\mathbf{b},\mathbf{c}\}$ with $i\in\{0,1\}$. 
These automorphisms can be simply rewritten as
\begin{align}\label{abc_auto}
	\mathbf{a}=\sigma^{s_a}(\mathbf{a}_0,\mathbf{a}_1),\,\mathbf{b}=\sigma^{s_b}(\mathbf{b}_0,\mathbf{b}_1),\,\mathbf{c}=\sigma^{s_c}(\mathbf{c}_0,\mathbf{c}_1).
\end{align}
We use the notation $\mathcal{A}^G$ to denote the group generated by these automorphisms. The group $\mathcal{A}^G$ is obviously a subgroup of the automorphism group $\text{Aut}(T)$. 

Following the conventions in \cite{BGK1,BGK2,BGK3}, we assign to each $(3,2)$-automaton a unique number in $\{1,\dots,5832\}$. 
For $\mathcal{A}$ mentioned above, define $\phi(\mathbf{a})=0$, $\phi(\mathbf{b})=1$ and $\phi(\mathbf{c})=2$. 
The number $n$ assigned to $\mathcal A$ is given by
\begin{equation}\label{n_s_relation}
\begin{aligned}
	n={}&1+\phi(\mathbf{a}_0)+3\phi(\mathbf{a}_1)+9\phi(\mathbf{b}_0)+27\phi(\mathbf{b}_1)+81\phi(\mathbf{c}_0)+243\phi(\mathbf{c}_1)
	\\& +729(s_a+2s_b+4s_c).
\end{aligned}
\end{equation}
In the sequel, we use the notation $\mathcal{A}_n$ to denote the automaton with number $n$, and the states of $\mathcal{A}_n$ are denoted by $\{\mathbf{a}_n,\mathbf{b}_n,\mathbf{c}_n\}$.  

For a vertex $v$ of $T$, denote the subtree of $T$ with root $v$ by $T_v$. The boundary $\partial T_v$ of $T_v$ is given by
\begin{equation*}
	\partial T_v=\left\{vv' : v'\text{ is an infinite sequence over } \left\{0,1\right\}\right\}.
\end{equation*}
Note that $T=T_{\varnothing}$ with $\varnothing$ being the empty word. Hence $\partial T=\partial T_{\varnothing}$. 
Define the \emph{uniform Bernoulli measure} $\mu$ on $\partial T$ by $\mu(\partial T_{v})=\frac{1}{2^n}$, where $n$ is the length of $v$. 
Then, any automorphism of $T$ admits a measure-preserving action on $\partial T$ in a natural way. 
Set $\mathcal{H} =L^2(\partial T,\mu)$. The \emph{Koopman representation} $\rho$ of $\text{Aut}(T)$ on $\mathcal{H}$ is defined as
\begin{equation*}
	(\rho (g)f)(w)=f(g^{-1}w),\qquad g\in \text{Aut}(T), f\in \mathcal{H}, w\in \partial T.
\end{equation*}
For any $g\in \text{Aut}(T)$, since $g$ preserves the measure $\mu$, $\rho(g)$ is a unitary operator on $\mathcal{H}$.

For each $n\in\{1,\dots,5832\}$, we deal with the operator tuple $A_n=(\rho(\mathbf{a}_n),\rho(\mathbf{b}_n),\rho(\mathbf{c}_n))$. For simplicity, denote the operators $\rho(\mathbf{a}_n)$, $\rho(\mathbf{b}_n)$ and $\rho(\mathbf{c}_n)$ by $a_n$, $b_n$ and $c_n$, respectively. Hence $A_n=(a_n,b_n,c_n)$. 
According to \eqref{abc_auto}, there exists a unitary operator $W:\mathcal{H}\rightarrow \mathcal{H}\oplus \mathcal{H}$ such that 
\begin{align*}
	&Wa_nW^*=\left(\begin{matrix}
		O &I\\I &O
	\end{matrix}\right)^{s_{n,a}}\left(\begin{matrix}
		\rho(\mathbf{a}_{n,0}) &O\\O &\rho(\mathbf{a}_{n,1})
	\end{matrix}\right),\\
	&Wb_nW^*=\left(\begin{matrix}
		O &I\\I &O
	\end{matrix}\right)^{s_{n,b}}\left(\begin{matrix}
		\rho(\mathbf{b}_{n,0}) &O\\O &\rho(\mathbf{b}_{n,1})
	\end{matrix}\right),\\
	&Wc_nW^*=\left(\begin{matrix}
		O &I\\I &O
	\end{matrix}\right)^{s_{n,c}}\left(\begin{matrix}
		\rho(\mathbf{c}_{n,0}) &O\\O &\rho(\mathbf{c}_{n,1})
	\end{matrix}\right). 
\end{align*}

To derive a dynamical map preserving the projective spectrum of $A_n$, we use the Schur complement argument \cite{Ga, GN, Sch}. 
For every $n\in \{1,\dots,5832\}$ and $z\in\mathbb{C}^3$, write 
\begin{align*}
	WA_n(z)W^*=\left(\begin{matrix}
		M^{(n)}_{11}(z) & M^{(n)}_{12}(z)\\ M^{(n)}_{21}(z) & M^{(n)}_{22}(z)
	\end{matrix}\right).
\end{align*}
Fix $i,j\in\{1,2\}$. For each $z\in\mathbb{C}^3$ such that $M_{ij}^{(n)}(z)$ is invertible, we define the Schur complement $S^{(n)}_{ij}(z)$ with pivot $M^{(n)}_{ij}(z)$ as
\begin{align*}
S^{(n)}_{ij}(z)&=M^{(n)}_{(3-i)(3-j)}(z)-M^{(n)}_{(3-i)j}(z)\left(M^{(n)}_{ij}(z)\right)^{-1}M^{(n)}_{i(3-j)}(z).
\end{align*}
Since $W$ is unitary, if $M_{ij}^{(n)}(z)$ is invertible, then $A_n(z)$ is invertible if and only if $S^{(n)}_{ij}(z)$ is invertible. 

Fix $n\in \{1,\dots,5832\}$. Suppose that there exist $i,j\in\{1,2\}$ and nonzero polynomial functions $p_k$ and $q_k$ with $k\in\{0,1,2\}$ such that for each $k$, $p_k$ and $q_k$ are coprime, and for every $z\in\mathbb{C}^3$ satisfying that $M_{ij}^{(n)}(z)$ is invertible, it holds that
\begin{align}\label{linear_sabc}
	S^{(n)}_{ij}(z)=\frac{p_0(z)}{q_0(z)}a_n+\frac{p_1(z)}{q_1(z)}b_n+\frac{p_2(z)}{q_2(z)}c_n.
\end{align} 
Choose a least common multiple $q$ of $q_0$, $q_1$ and $q_2$ and denote $F=(qp_0/q_0,qp_1/q_1,qp_2/q_2)$. 
For such $F$ and any $z\in P(A_n)$ satisfying $M_{ij}^{(n)}(z)$ is invertible, it holds that $F(z)\in P(A_n)$. 
If $F$ additionally preserves the whole $P(A_n)$, then 
we call $F$ a \emph{spectral dynamical map} of $A_n$ induced by $S^{(n)}_{ij}(z)$. In fact, in this case, every iterate of $F$ also preserves the whole $P(A_n)$. For a fixed Schur complement, the induced map is determined up to multiplication by a nonzero constant if $a_n$, $b_n$ and $c_n$ are linearly independent.

Different automata may yield operator tuples admitting the same spectral dynamical map. To reduce repeated computations, we introduce two self-maps $\alpha$ and $\beta$ of $\{1,\dots,5832\}$. 
Define 
\begin{align*}
	\alpha(n)={}&n+2s_{n,a}(\phi(\mathbf{a}_{n,0})-\phi(\mathbf{a}_{n,1}))+18s_{n,b}(\phi(\mathbf{b}_{n,0})-\phi(\mathbf{b}_{n,1}))\\&+162s_{n,c}(\phi(\mathbf{c}_{n,0})-\phi(\mathbf{c}_{n,1})),\\
	\beta(n)={}&n+729(7-2(s_{n,a}+2s_{n,b}+4s_{n,c})),
\end{align*}
for any $n\in\{1,\dots,5832\}$. 
The following lemmas show that these functions preserve the projective spectrum and the spectral dynamical maps of the associated operator tuple.

\begin{lem}\label{lem_inv}
	For any operator tuple $A_n=(a_n,b_n,c_n)$ with $n\in \{1,\dots,5832\}$, the following hold:
	\\\emph{(i)} $A_{\alpha(n)}=(a_n^{-1},b_n^{-1},c_n^{-1})$;
	\\\emph{(ii)} $P(A_n)=P(A_{\alpha(n)})$;
	\\\emph{(iii)} if $A_n$ admits a spectral dynamical map $F$, then $F$ is also a spectral dynamical map of $A_{\alpha(n)}$.
\end{lem}
\pf 
We first prove (i). Direct computation yields that
\begin{align*}
	&\mathbf{a}_n^{-1}=\sigma^{s_{n,a}}\left(\mathbf{a}_{n,\sigma^{s_{n,a}}(0)}^{-1},\mathbf{a}_{n,\sigma^{s_{n,a}}(1)}^{-1}\right),\\
	&\mathbf{b}_n^{-1}=\sigma^{s_{n,b}}\left(\mathbf{b}_{n,\sigma^{s_{n,b}}(0)}^{-1},\mathbf{b}_{n,\sigma^{s_{n,b}}(1)}^{-1}\right),\\
	&\mathbf{c}_n^{-1}=\sigma^{s_{n,c}}\left(\mathbf{c}_{n,\sigma^{s_{n,c}}(0)}^{-1},\mathbf{c}_{n,\sigma^{s_{n,c}}(1)}^{-1}\right).
\end{align*}
According to \eqref{n_s_relation}, we have that $\mathcal{A}_{\alpha(n)}$ is the automaton satisfying
\begin{align*}
	s_{\alpha(n),a}=s_{n,a},\; s_{\alpha(n),b}=s_{n,b},\; s_{\alpha(n),c}=s_{n,c},
\end{align*}
and 
\begin{align*}
	&(\phi(\mathbf{a}_{\alpha(n),0}),\phi(\mathbf{a}_{\alpha(n),1}))=\left(\phi\left(\mathbf{a}_{n,\sigma^{s_{n,a}}(0)}\right),\phi\left(\mathbf{a}_{n,\sigma^{s_{n,a}}(1)}\right)\right),\\
	&(\phi(\mathbf{b}_{\alpha(n),0}),\phi(\mathbf{b}_{\alpha(n),1}))=\left(\phi\left(\mathbf{b}_{n,\sigma^{s_{n,b}}(0)}\right),\phi\left(\mathbf{b}_{n,\sigma^{s_{n,b}}(1)}\right)\right),\\
	&(\phi(\mathbf{c}_{\alpha(n),0}),\phi(\mathbf{c}_{\alpha(n),1}))=\left(\phi\left(\mathbf{c}_{n,\sigma^{s_{n,c}}(0)}\right),\phi\left(\mathbf{c}_{n,\sigma^{s_{n,c}}(1)}\right)\right).
\end{align*}
By \eqref{abc_auto}, one verifies that the automorphisms $\mathbf{a}_{\alpha(n)}$ and $\mathbf{a}_n^{-1}$ are the same. Hence $a_{\alpha(n)}=a_n^{-1}$. Similarly, it holds that $b_{\alpha(n)}=b_n^{-1}$ and $c_{\alpha(n)}=c_n^{-1}$.
Therefore, $A_{\alpha(n)}=(a_n^{-1},b_n^{-1},c_n^{-1})$. 

We now prove (ii). 
Define $C:\mathcal{H}\to\mathcal{H}$, $C(f)=\bar{f}$ for any $f\in\mathcal{H}$. 
For any $z=(z_0,z_1,z_2)\in\mathbb{C}^3$, $f\in\mathcal{H}$ and $x\in\partial T$, since $a_n$, $b_n$ and $c_n$ are unitary,
\begin{equation}\label{C_conj_C}
	\begin{aligned}
	C(A_n(z))^*Cf(x)&=C\left(\overline{z_0}a_n^{-1}+\overline{z_1}b_n^{-1}+\overline{z_2}c_n^{-1}\right)Cf(x)\\
	&=C\left(\overline{z_0}a_n^{-1}\overline{f(x)}+\overline{z_1}b_n^{-1}\overline{f(x)}+\overline{z_2}c_n^{-1}\overline{f(x)}\right)\\
	&=z_0C\overline{f(\mathbf{a}_n x)}+z_1C\overline{f(\mathbf{b}_n x)}+z_2C\overline{f(\mathbf{c}_nx)}\\
	&=z_0f(\mathbf{a}_n x)+z_1f(\mathbf{b}_n x)+z_2f(\mathbf{c}_n x)\\
	&=z_0a_n^{-1}f(x)+z_1b_n^{-1}f(x)+z_2c_n^{-1}f(x)\\
	&=A_{\alpha(n)}(z)f(x).
	\end{aligned}
\end{equation}
Thus $A_{\alpha(n)}(z)=C(A_n(z))^*C$. It follows that $A_{\alpha(n)}(z)$ is invertible if and only if $A_n(z)$ is invertible, so we have $P(A_n)=P(A_{\alpha(n)})$. 

For (iii), assume that $A_n$ admits a spectral dynamical map $F$ induced by $S^{(n)}_{ij}(z)$ for some $i,j\in\{1,2\}$. By the definition of $C$, it holds that 
\begin{align*}
	WCW^*=\left(\begin{matrix}
		C & O\\ O & C
	\end{matrix}\right).
\end{align*}
Hence 
\begin{align*}
	WA_{\alpha(n)}(z)W^*&=WC(A_n(z))^*CW^*\\
	&=\left(\begin{matrix}
		C & O\\ O & C
	\end{matrix}\right)\left(\begin{matrix}
		M^{(n)}_{11}(z) & M^{(n)}_{12}(z)\\ M^{(n)}_{21}(z) & M^{(n)}_{22}(z)
	\end{matrix}\right)^*\left(\begin{matrix}
		C & O\\ O & C
	\end{matrix}\right)\\
	&=\left(\begin{matrix}
		C\left(M^{(n)}_{11}(z)\right)^*C & C\left(M^{(n)}_{21}(z)\right)^*C\\ C\left(M^{(n)}_{12}(z)\right)^*C & C\left(M^{(n)}_{22}(z)\right)^*C
	\end{matrix}\right),
\end{align*}
and
\begin{align*}
	S^{(\alpha(n))}_{ji}(z)&=M^{(\alpha(n))}_{(3-j)(3-i)}(z)-M^{(\alpha(n))}_{(3-j)i}(z)\left(M^{(\alpha(n))}_{ji}(z)\right)^{-1}M^{(\alpha(n))}_{j(3-i)}(z)\\
	&=C\left(\left(M^{(n)}_{(3-i)(3-j)}(z)\right)^*-\left(M^{(n)}_{i(3-j)}(z)\right)^*\left(\left(M^{(n)}_{ij}(z)\right)^*\right)^{-1}\left(M^{(n)}_{(3-i)j}(z)\right)^*\right)C\\
	&=C\left(M^{(n)}_{(3-i)(3-j)}(z)-M^{(n)}_{(3-i)j}(z)\left(M^{(n)}_{ij}(z)\right)^{-1}M^{(n)}_{i(3-j)}(z)\right)^*C\\
	&=C\left(S^{(n)}_{ij}(z)\right)^*C.
\end{align*}
According to \eqref{C_conj_C} and the definition of spectral dynamical map, $F$ is also a spectral dynamical map of $A_{\alpha(n)}$, which is induced by $S^{(\alpha(n))}_{ji}(z)$. 
This completes the proof.
\zb\\

Let $\mathbf{t}$ be an automorphism on $T$ satisfying $\mathbf{t}=\sigma(\mathbf{t},\mathbf{t})$. Write $t=\rho(\mathbf{t})$.
\begin{lem}\label{lem_mult}
	For any operator tuple $A_n=(a_n,b_n,c_n)$ with $n\in \{1,\dots,5832\}$, the following hold:
	\\\emph{(i)} $A_{\beta(n)}=(ta_n,tb_n,tc_n)$;
	\\\emph{(ii)} $P(A_n)=P(A_{\beta(n)})$;
	\\\emph{(iii)} if $A_n$ admits a spectral dynamical map $F$, then $F$ is also a spectral dynamical map of $A_{\beta(n)}$.
\end{lem}
\pf We first prove (i). One computes that
\begin{align*}
	&\mathbf{t}\mathbf{a}_n=\sigma^{1-s_{n,a}}(\mathbf{t}\mathbf{a}_{n,0},\mathbf{t}\mathbf{a}_{n,1}),
\\ 	&\mathbf{t}\mathbf{b}_n=\sigma^{1-s_{n,b}}(\mathbf{t}\mathbf{b}_{n,0},\mathbf{t}\mathbf{b}_{n,1}),\\
  &\mathbf{t}\mathbf{c}_n=\sigma^{1-s_{n,c}}(\mathbf{t}\mathbf{c}_{n,0},\mathbf{t}\mathbf{c}_{n,1}).
\end{align*}
By \eqref{n_s_relation}, one checks that $\mathcal{A}_{\beta(n)}$ is the automaton satisfying
\begin{align*}
	s_{\beta(n),a}=1-s_{n,a},\; s_{\beta(n),b}=1-s_{n,b},\; s_{\beta(n),c}=1-s_{n,c},
\end{align*}
and 
\begin{align*}
	&(\phi(\mathbf{a}_{\beta(n),0}),\phi(\mathbf{a}_{\beta(n),1}))=\left(\phi(\mathbf{a}_{n,0}),\phi(\mathbf{a}_{n,1})\right),\\
	&(\phi(\mathbf{b}_{\beta(n),0}),\phi(\mathbf{b}_{\beta(n),1}))=\left(\phi(\mathbf{b}_{n,0}),\phi(\mathbf{b}_{n,1})\right),\\
	&(\phi(\mathbf{c}_{\beta(n),0}),\phi(\mathbf{c}_{\beta(n),1}))=\left(\phi(\mathbf{c}_{n,0}),\phi(\mathbf{c}_{n,1})\right).
\end{align*}
By an argument similar to that of Lemma \ref{lem_inv}, we have that $A_{\beta(n)}=(ta_n,tb_n,tc_n)$. 

For any $z=(z_0,z_1,z_2)\in\mathbb{C}^3$, $A_{\beta(n)}(z)=tA_n(z)$. Since $t$ is unitary, (ii) holds. 

We now show (iii). Assume that $A_n$ admits a spectral dynamical map $F$ induced by $S^{(n)}_{ij}(z)$ for some $i,j\in\{1,2\}$. Since $\mathbf{t}=\sigma(\mathbf{t},\mathbf{t})$ and $t=\rho(\mathbf{t})$, we have 
\begin{align*}
	WtW^*=\left(\begin{matrix}
		O & t\\ t & O
	\end{matrix}\right).
\end{align*}
It follows that
\begin{align*}
	WA_{\beta(n)}(z)W^*&=WtA_n(z)W^*\\
	&=\left(\begin{matrix}
		O & t\\ t & O
	\end{matrix}\right)\left(\begin{matrix}
		M^{(n)}_{11}(z) & M^{(n)}_{12}(z)\\ M^{(n)}_{21}(z) & M^{(n)}_{22}(z)
	\end{matrix}\right)\\
	&=\left(\begin{matrix}
		tM^{(n)}_{21}(z) & tM^{(n)}_{22}(z)\\ tM^{(n)}_{11}(z) & tM^{(n)}_{12}(z)
	\end{matrix}\right),
\end{align*}
and
\begin{align*}
	S^{(\beta(n))}_{(3-i)j}(z)&=M^{(\beta(n))}_{i(3-j)}(z)-M^{(\beta(n))}_{ij}(z)\left(M^{(\beta(n))}_{(3-i)j}(z)\right)^{-1}M^{(\beta(n))}_{(3-i)(3-j)}(z)\\
	&=tM^{(n)}_{(3-i)(3-j)}(z)-tM^{(n)}_{(3-i)j}(z)\left(tM^{(n)}_{ij}(z)\right)^{-1}tM^{(n)}_{i(3-j)}(z)\\
	&=tS^{(n)}_{ij}(z).
\end{align*}
By the definition of spectral dynamical map, $S^{(\beta(n))}_{(3-i)j}(z)$ also induces $F$, finishing the proof.
\zb\\

Using the relation in \eqref{n_s_relation}, one verifies that under composition, the maps $\alpha$ and $\beta$ generate exactly eight distinct self-maps
\begin{align}\label{comp_ab}
	\{id,\;\alpha, \;\beta, \;\beta\circ\alpha, \;\alpha\circ\beta, 
	\;\alpha\circ\beta\circ\alpha, \;\beta\circ\alpha\circ\beta,\beta\circ\alpha\circ\beta\circ\alpha\}
\end{align}
of $\{1,\ldots,5832\}$, where $id$ is the identity map. Successive applications of Lemmas \ref{lem_inv} and \ref{lem_mult} yield the following description of the operator tuples associated with these maps.
\begin{prop}\label{prop_equ_tuple}
	For any operator tuple $A_n=(a_n,b_n,c_n)$ with $n\in \{1,\dots,5832\}$, it holds that 
	\\\emph{(i)} $A_{\alpha(n)}=(a_n^{-1},b_n^{-1},c_n^{-1})$;
	\\\emph{(ii)} $A_{\beta(n)}=(ta_n,tb_n,tc_n)$;
	\\\emph{(iii)} $A_{\beta\circ\alpha(n)}=(ta_n^{-1},tb_n^{-1},tc_n^{-1})$;
	\\\emph{(iv)} $A_{\alpha\circ\beta(n)}=(a_n^{-1}t,b_n^{-1}t,c_n^{-1}t)$;
	\\\emph{(v)} $A_{\alpha\circ \beta\circ \alpha(n)}=(a_nt,b_nt,c_nt)$;
	\\\emph{(vi)} $A_{\beta\circ \alpha\circ \beta(n)}=(ta_n^{-1}t,tb_n^{-1}t,tc_n^{-1}t)$;
	\\\emph{(vii)} $A_{\beta\circ \alpha\circ \beta\circ \alpha(n)}=(ta_nt,tb_nt,tc_nt)$.
	
	The eight operator tuples, including \(A_n\), have the same projective spectrum. If any one of them admits a spectral dynamical map \(F\), then each of them admits \(F\).
\end{prop}

In addition to $\alpha$ and $\beta$, we consider the permutations of the states of an automaton, which yield at most six distinct automata, including the original one. Such a transformation permutes the entries of the associated Koopman operator tuple and hence induces a permutation of the coordinates in the operator pencil. For any $n\in \{1,\dots,5832\}$, let $\mathcal{A}_m$ be an automaton induced by permuting the states of $\mathcal{A}_n$. Then, there exists a coordinate permutation $Q$ such that $A_m(z)=A_n(Qz)$. 
Hence $P(A_m)=Q^{-1}(P(A_n))$, and $WA_m(z)W^*=WA_n(Qz)W^*$. Consequently, for each pivot position $(i,j)$ with $i,j\in\{1,2\}$, $F$ is a spectral dynamical map of $A_n$ induced by $S_{ij}^{(n)}$ if and only if $Q^{-1}\circ F\circ Q$ is a spectral dynamical map of $A_m$ induced by $S_{ij}^{(m)}$. We say that two maps $F$ and $G$ are conjugate by a coordinate permutation $Q$ if $G=Q^{-1}\circ F\circ Q$.

The permutations of states and the compositions of $\alpha$ and $\beta$ give an equivalence relation on $\{\mathcal{A}_1,\dots,\mathcal{A}_{5832}\}$ in a natural way. For $n,m\in\{1,\dots,5832\}$, $\mathcal{A}_n$ and $\mathcal{A}_m$ are said to be \emph{equivalent}, if there exists a function $\gamma $ in \eqref{comp_ab} such that $\mathcal{A}_m$ coincides with $\mathcal{A}_{\gamma(n)}$ up to a permutation of states. In particular, this equivalence relation preserves the existence of the spectral dynamical map. It is worth mentioning that two equivalent automata may generate non-isomorphic groups, and two automata that generate isomorphic groups may belong to different equivalence classes. 

According to \cite{BGK2}, each group generated by an automaton numbered $1$ through $729$ is the trivial group and each group generated by an automaton numbered $5104$ through $5832$ is the cyclic group of order $2$. We exclude these automata because, in each case, all three states induce the same automorphism. Therefore we consider only the automata numbered $730$ through $5103$. Those automata are divided into $144$ equivalence classes under the relation above. Moreover, there are exactly $52$ equivalence classes such that every automaton lying in them has two states whose corresponding automorphisms coincide. We also exclude these cases and henceforth consider the remaining $92$ classes.

We choose a representative from each of the $92$ classes. They are automata $\mathcal A_n$ with $n\in N$, where
\begin{align*}
	N=\{&
	739,\;740,\;741,\;743,\;744,\;747,\;748,\;749,\;750,\;752,\;753,\;756,\;766,\;767,\;768,\\&
	770,\;771,\;774,\;775,\;776,\;777,\;779,\;780,\;783,\;802,\;803,\;804,\;806,\;807,\;810,\\&
	838,\;839,\;840,\;842,\;843,\;846,\;847,\;848,\;849,\;851,\;852,\;855,\;856,\;857,\;858,\\&
	860,\;861,\;864,\;865,\;866,\;869,\;870,\;874,\;875,\;876,\;878,\;879,\;882,\;883,\;884,\\&
	885,\;887,\;888,\;891,\;919,\;923,\;924,\;928,\;929,\;930,\;932,\;933,\;936,\;937,\;938,\\&
	939,\;941,\;942,\;945,\;955,\;956,\;959,\;960,\;963,\;964,\;965,\;966,\;968,\;969,\;972,\\&
	1145,\;1227\}.
\end{align*}
For each of the $92$ automata listed above, we will determine whether its associated Koopman operator tuple admits spectral dynamical maps induced by Schur complements in the next two sections.

\section{Construction of spectral dynamical maps}\label{sec_cons_sdm}

In this section, we construct seven spectral dynamical maps $F_1,\ldots,F_7$. Let
\begin{align*}
	N_1=\{&
741,\;749,\;767,\;775,\;783,\;804,\;852,\;861,\;865,\\&
878,\;919,\;928,\;932,\;936,\;945,\;969,\;1145,\;1227\},
\end{align*}
which is a subset of $N$ containing $18$ elements. We show that each $A_n$ with $n\in N_1\setminus{\{932\}}$ admits exactly one of the seven maps, while $A_{932}$ admits exactly two. This is the following theorem. 
\begin{thm}\label{thm_cons_sdm}
	For each $n\in N_1$, $A_n$ admits at least one spectral dynamical map induced by a Schur complement.
\end{thm}

Theorem \ref{thm_cons_sdm} follows immediately from Propositions \ref{741_852_945}, \ref{749_878_969}, \ref{767_919}, \ref{804_865}, \ref{775_783_1227}, \ref{861_932_936} and \ref{928_932}. In fact, each of these propositions constructs one of the maps $F_1,\ldots,F_7$ by specifying the tuples and Schur complements used in the construction, and determines the preimage of the projective spectrum of the tuple under the corresponding map. 

We group these propositions according to the form of the pivot. By \eqref{n_s_relation}, every $n\in N$ satisfies $s_{n,a}=1$ and $s_{n,b}=s_{n,c}=0$. Hence, for $z=(z_0,z_1,z_2)\in\mathbb{C}^3$,
\begin{align}\label{matrix_An}
	WA_n(z)W^*=\left(\begin{matrix}
		z_1\rho(\mathbf{b}_{n,0})+z_2\rho(\mathbf{c}_{n,0}) &z_0\rho(\mathbf{a}_{n,1})\\
		z_0\rho(\mathbf{a}_{n,0}) &z_1\rho(\mathbf{b}_{n,1})+z_2\rho(\mathbf{c}_{n,1})
	\end{matrix}\right).
\end{align}
Thus, each off-diagonal entry is a scalar multiple of a single state operator, and each diagonal entry is either a scalar multiple or a linear combination of two distinct state operators. Propositions \ref{741_852_945}, \ref{749_878_969}, \ref{767_919} and \ref{804_865} use pivots which are scalar multiples, while Propositions \ref{775_783_1227}, \ref{861_932_936} and \ref{928_932} use pivots which are linear combinations. 

We first consider pivots which are scalar multiples of a single state operator. The corresponding Schur complements yield the four quadratic maps $F_1,\ldots,F_4$. For each of those maps, the preimage of the corresponding projective spectrum is shown to be the projective spectrum itself. 

We begin by considering $A_{741}$, $A_{852}$ and $A_{945}$. According to \cite{BGK2}, $\mathcal{A}_{852}^G$ is isomorphic to the Basilica group. Moreover, the automaton $\mathcal{A}_{852}$ is equivalent to $\mathcal{A}_{1720}$, which was studied in \cite{LH}. The spectral dynamical map studied there is conjugate to $F_1$ by the transposition of the first two coordinates.
\begin{prop}\label{741_852_945}
	The operator tuples $A_{741}$, $A_{852}$ and $A_{945}$ admit a common spectral dynamical map $F_1$ defined by
	\begin{align*}
		F_1(z)=((z_1+z_2)z_2,(z_1+z_2)z_1,-z_0^2),
	\end{align*}	
	where $z=(z_0,z_1,z_2)\in\mathbb{C}^3$. This map is induced by $S^{(741)}_{12}(z)$, $S^{(741)}_{22}(z)$ for $A_{741}$; $S^{(852)}_{11}(z)$, $S^{(852)}_{12}(z)$ for $A_{852}$; and $S^{(945)}_{11}(z)$, $S^{(945)}_{12}(z)$, $S^{(945)}_{21}(z)$ for $A_{945}$. 
	Moreover, $F_1^{-1}(P(A_n))=P(A_n)$ for every $n\in\{741,852,945\}$.
\end{prop}
\pf We begin by proving that $F_1$ is a spectral dynamical map of $A_{741}$ induced by $S^{(741)}_{12}(z)$. According to \eqref{n_s_relation}, $\mathbf{a}_{741}=\sigma(\mathbf{c}_{741},\mathbf{a}_{741})$, $\mathbf{b}_{741}=(\mathbf{b}_{741},\mathbf{a}_{741})$ and $\mathbf{c}_{741}=(\mathbf{a}_{741},\mathbf{a}_{741})$. Hence
\begin{align}\label{mat_741}
	WA_{741}(z)W^*=\left(\begin{matrix}
		z_1b_{741}+z_2a_{741} & z_0a_{741}\\ z_0c_{741} & (z_1+z_2)a_{741}
	\end{matrix}\right).
\end{align}
The entry $M^{(741)}_{12}(z)=z_0a_{741}$ is invertible if and only if $z_0\neq 0$, in which case
\begin{align*}
	S^{(741)}_{12}(z)=&z_0c_{741}-((z_1+z_2)a_{741})\frac{a_{741}^{-1}}{z_0}(z_1b_{741}+z_2a_{741})\\&=\frac{z_0^2c_{741}-(z_1+z_2)z_1b_{741}-(z_1+z_2)z_2a_{741}}{z_0} .
\end{align*}
Therefore, to show that $F_1$ is a spectral dynamical map of $A_{741}$ induced by $S^{(741)}_{12}(z)$, it remains to verify that $F_1(P(A_{741}))\subseteq P(A_{741})$. 

We prove that $F_1^{-1}(P(A_{741}))=P(A_{741})$ directly. If $z_0\neq 0$, then $A_{741}(z)$ is invertible, if and only if $S^{(741)}_{12}(z)$ is invertible, if and only if $-z_0S^{(741)}_{12}(z)=A_{741}(F_1(z))$ is invertible. If $z_0=0$, then \eqref{mat_741} yields that $A_{741}(z)$ is invertible if and only if both $z_1b_{741}+z_2a_{741}$ and $(z_1+z_2)a_{741}$ are invertible. 
Since $a_{741}$ is unitary, this holds if and only if $(z_1+z_2)z_1b_{741}+(z_1+z_2)z_2a_{741}$ is invertible, which is exactly $A_{741}(F_1(z))$ with $z_0=0$. Combining the two cases gives $z\in P(A_{741})$ if and only if $F_1(z)\in P(A_{741})$. Hence $F_1^{-1}(P(A_{741}))=P(A_{741})$. It follows that $F_1$ is a spectral dynamical map of $A_{741}$. 

By similar arguments, one checks that $S^{(741)}_{22}(z)$, $S^{(852)}_{11}(z)$, $S^{(852)}_{12}(z)$, $S^{(945)}_{11}(z)$, $S^{(945)}_{12}(z)$ and $S^{(945)}_{21}(z)$ also induce $F_1$. And for each $n\in\{852,945\}$, the proof of $F^{-1}_1(P(A_n))=P(A_n)$ is similar. 
\zb\\

\begin{prop}\label{749_878_969}
	The operator tuples $A_{749}$, $A_{878}$ and $A_{969}$ admit a common spectral dynamical map $F_2$ defined by
	\begin{align*}
		F_2(z)=((z_1+z_2)z_2,-z_0^2,(z_1+z_2)z_1),
	\end{align*}	
	where $z=(z_0,z_1,z_2)\in\mathbb{C}^3$. This map is induced by $S^{(749)}_{12}(z)$, $S^{(749)}_{22}(z)$ for $A_{749}$; $S^{(878)}_{11}(z)$, $S^{(878)}_{12}(z)$, $S^{(878)}_{21}(z)$ for $A_{878}$; and $S^{(969)}_{11}(z)$, $S^{(969)}_{21}(z)$ for $A_{969}$. 
	Moreover, $F_2^{-1}(P(A_n))=P(A_n)$ for every $n\in\{749,878,969\}$.
\end{prop}
The proof uses the same argument as in Proposition \ref{741_852_945}. We omit the details.

For $A_{767}$ and $A_{919}$, the proof is different. According to \cite{BGK2}, $\mathcal{A}_{767}^G$ is isomorphic to the infinite cyclic group $\mathbb{Z}$, and $\mathcal{A}_{919}^G$ is isomorphic to the infinite dihedral group $D_{\infty}$. 
\begin{prop}\label{767_919}
	The operator tuples $A_{767}$ and $A_{919}$ admit a common spectral dynamical map $F_3$ defined by
	\begin{align*}
		F_3(z)=(z_0^2-2z_1z_2,-z_1^2,-z_2^2),
	\end{align*}	
	where $z=(z_0,z_1,z_2)\in\mathbb{C}^3$. This map is induced by $S^{(767)}_{21}(z)$ for $A_{767}$; and $S^{(919)}_{12}(z)$, $S^{(919)}_{21}(z)$ for $A_{919}$. 
	Moreover, $F_3^{-1}(P(A_n))=P(A_n)$ for every $n\in\{767,919\}$.
\end{prop}
\pf 
We first consider $A_{767}$ and $S^{(767)}_{21}(z)$. The relation \eqref{n_s_relation} gives that $\mathbf{a}_{767}=\sigma(\mathbf{b}_{767},\mathbf{a}_{767})$, $\mathbf{b}_{767}=(\mathbf{b}_{767},\mathbf{b}_{767})$ and $\mathbf{c}_{767}=(\mathbf{a}_{767},\mathbf{a}_{767})$. Thus
\begin{align}\label{mat_767}
	WA_{767}(z)W^*=\left(\begin{matrix}
		z_1b_{767}+z_2a_{767} & z_0a_{767}\\ z_0b_{767} & z_1b_{767}+z_2a_{767}
	\end{matrix}\right).
\end{align}
Hence, if $M^{(767)}_{21}(z)=z_0b_{767}$ is invertible, then $z_0\neq 0$ and 
\begin{align*}
	S^{(767)}_{21}(z)=z_0a_{767}-(z_1b_{767}+z_2a_{767})\frac{b_{767}^{-1}}{z_0}(z_1b_{767}+z_2a_{767}).
\end{align*}
According to \cite{BGK2}, $\mathbf{b}_{767}=\mathbf{e}$ and $\mathbf{a}_{767}^2=\mathbf{c}_{767}$, where $\mathbf{e}$ is the identity automorphism. 
Hence $b_{767}=I$, $a_{767}^2=c_{767}$ and
\begin{align*}
	S^{(767)}_{21}(z)=\frac{(z_0^2-2z_1z_2)a_{767}-z_1^2b_{767}-z_2^2c_{767}}{z_0},
\end{align*}
yielding the map $F_3$. 

We now prove that $F_3^{-1}(P(A_{767}))=P(A_{767})$. When $z_0\neq 0$, $A_{767}(z)$ is invertible if and only if $z_0S^{(767)}_{21}(z)=A_{767}(F_3(z))$ is invertible. When $z_0=0$, according to \eqref{mat_767}, $A_{767}(z)$ is invertible, if and only if $z_1b_{767}+z_2a_{767}$ is invertible, if and only if $-(z_1b_{767}+z_2a_{767})^2$ is invertible, which is exactly $A_{767}(F_3(z))$ with $z_0=0$. 
The above two cases yield that $z\in P(A_{767})$ if and only if $F_3(z)\in P(A_{767})$. Hence $F_3^{-1}(P(A_{767}))=P(A_{767})$ and $F_3$ is a spectral dynamical map of $A_{767}$. 

We turn to the proof for $A_{919}$ and $S^{(919)}_{12}(z)$. By \eqref{n_s_relation}, we have $\mathbf{a}_{919}=\sigma(\mathbf{a}_{919},\mathbf{a}_{919})$, $\mathbf{b}_{919}=(\mathbf{a}_{919},\mathbf{b}_{919})$ and $\mathbf{c}_{919}=(\mathbf{c}_{919},\mathbf{a}_{919})$. So 
\begin{align}\label{mat_919}
	WA_{919}(z)W^*=\left(\begin{matrix}
		z_1a_{919}+z_2c_{919} & z_0a_{919}\\ z_0a_{919} & z_1b_{919}+z_2a_{919}
	\end{matrix}\right).
\end{align} 
The entry $M^{(919)}_{12}(z)$ is invertible if and only if $z_0\neq 0$. 
When $z_0\neq 0$, 
\begin{align*}
	S^{(919)}_{12}(z)=z_0a_{919}-(z_1b_{919}+z_2a_{919})\frac{a_{919}^{-1}}{z_0}(z_1a_{919}+z_2c_{919}).
\end{align*}
One checks that $\mathbf{a}_{919}^2=\mathbf{b}_{919}^2=\mathbf{e}$. 
By \cite{BGK2}, it also holds that $\mathbf{a}_{919}\mathbf{b}_{919}\mathbf{a}_{919}=\mathbf{c}_{919}$. 
Thus $a_{919}^2=b_{919}^2=I$ and $a_{919}b_{919}a_{919}=c_{919}$. 
It follows that $b_{919}a_{919}c_{919}=a_{919}$ and 
\begin{align*}
	S^{(919)}_{12}(z)=\frac{(z_0^2-2z_1z_2)a_{919}-z_1^2b_{919}-z_2^2c_{919}}{z_0},
\end{align*}
giving the map $F_3$. 

It remains to show that $F_3^{-1}(P(A_{919}))=P(A_{919})$. When $z_0\neq 0$, $A_{919}(z)$ is invertible if and only if $z_0S^{(919)}_{12}(z)=A_{919}(F_3(z))$ is invertible. When $z_0=0$, \eqref{mat_919} gives that $A_{919}(z)$ is invertible if and only if both $z_1a_{919}+z_2c_{919}$ and $z_1b_{919}+z_2a_{919}$ are invertible. Since $a_{919}$ and $b_{919}$ are unitary, $z_1a_{919}+z_2c_{919}$ is invertible if and only if $b_{919}a_{919}(z_1a_{919}+z_2c_{919})=z_1b_{919}+z_2a_{919}$ is invertible. Hence $A_{919}(z)$ is invertible, if and only if $z_1b_{919}+z_2a_{919}$ is invertible, if and only if $b_{919}(b_{919}(z_1b_{919}+z_2a_{919}))^2$ is invertible, which is exactly $-A_{919}(F_3(z))$ with $z_0=0$. 
The above two cases yield that $z\in P(A_{919})$ if and only if $F_3(z)\in P(A_{919})$. Hence $F_3^{-1}(P(A_{919}))=P(A_{919})$ and $F_3$ is a spectral dynamical map of $A_{919}$. For $S^{(919)}_{21}(z)$, the proof is similar. 
\zb\\

In the next proposition, we prove that $A_{804}$ and $A_{865}$ admit a common spectral dynamical map $F_4$. By \cite{BGK2}, $\mathcal{A}_{804}^G$ and $\mathcal{A}_{865}^G$ are also isomorphic to $\mathbb{Z}$ and $D_{\infty}$, respectively. 
\begin{prop}\label{804_865}
	The operator tuples $A_{804}$ and $A_{865}$ admit a common spectral dynamical map $F_4$ defined by
	\begin{align*}
		F_4(z)=(z_0^2-2z_1z_2,-z_2^2,-z_1^2),
	\end{align*}	
	where $z=(z_0,z_1,z_2)\in\mathbb{C}^3$. This map is induced by $S^{(804)}_{21}(z)$ for $A_{804}$; and $S^{(865)}_{12}(z)$, $S^{(865)}_{21}(z)$ for $A_{865}$. 
	Moreover, $F_4^{-1}(P(A_n))=P(A_n)$ for every $n\in\{804,865\}$.
\end{prop}
\pf To start with, we consider $A_{804}$ and $S^{(804)}_{21}(z)$. Using \eqref{n_s_relation}, we know that $\mathbf{a}_{804}=\sigma(\mathbf{c}_{804},\mathbf{a}_{804})$, $\mathbf{b}_{804}=(\mathbf{c}_{804},\mathbf{c}_{804})$ and $\mathbf{c}_{804}=(\mathbf{a}_{804},\mathbf{a}_{804})$. Hence
\begin{align}\label{mat_804}
	WA_{804}(z)W^*=\left(\begin{matrix}
		z_1c_{804}+z_2a_{804} & z_0a_{804}\\ z_0c_{804} & z_1c_{804}+z_2a_{804}
	\end{matrix}\right).
\end{align} 
When $M^{(804)}_{21}(z)$ is invertible, $z_0\neq 0$ and 
\begin{align*}
	S^{(804)}_{21}(z)=z_0a_{804}-(z_1c_{804}+z_2a_{804})\frac{c_{804}^{-1}}{z_0}(z_1c_{804}+z_2a_{804}).
\end{align*}
According to \cite{BGK2}, $\mathbf{c}_{804}=\mathbf{a}_{804}^{-2}$ and $\mathbf{b}_{804}=\mathbf{a}_{804}^4$. So $a_{804}c_{804}^{-1}a_{804}=b_{804}$ and 
\begin{align*}
	S^{(804)}_{21}(z)=\frac{(z_0^2-2z_1z_2)a_{804}-z_2^2b_{804}-z_1^2c_{804}}{z_0}, 
\end{align*}
leading to the map $F_4$.

We now show that $F_4^{-1}(P(A_{804}))=P(A_{804})$. If $z_0\neq 0$, then $A_{804}(z)$ is invertible if and only if $z_0S^{(804)}_{21}(z)=A_{804}(F_4(z))$ is invertible. If $z_0=0$, then \eqref{mat_804} yields that $A_{804}(z)$ is invertible if and only if $z_1c_{804}+z_2a_{804}$ is invertible. 
Since $c_{804}$ is unitary, this holds if and only if $c_{804}(c_{804}^{-1}(z_1c_{804}+z_2a_{804}))^2$ is invertible, which is exactly $-A_{804}(F_4(z))$ with $z_0=0$. It follows that $z\in P(A_{804})$ if and only if $F_4(z)\in P(A_{804})$. Hence $F_4^{-1}(P(A_{804}))=P(A_{804})$ and $F_4$ is a spectral dynamical map of $A_{804}$.

For $A_{865}$, since, according to \cite{BGK2}, $\mathbf{a}_{865}^2=\mathbf{b}_{865}^2=\mathbf{e}$ and $\mathbf{a}_{865}\mathbf{b}_{865}\mathbf{a}_{865}=\mathbf{c}_{865}$, the proof is similar to that for $A_{919}$ in Proposition \ref{767_919}. 
\zb\\

We now turn to pivots which are linear combinations of two distinct state operators, whose corresponding Schur complements yield the three cubic maps $F_5,F_6,F_7$. We first establish an invertibility criterion for such pivots.
\begin{lem}\label{linear_inverse}
	If $a,b\in B(\mathcal{H})$ are invertible operators satisfying that $ab^{-1}=ba^{-1}$, $a\neq b$ and $a\neq -b$, then, 
	for any $k_0,k_1\in\mathbb{C}$, $k_0a+k_1b$ is invertible if and only if $k_0^2\neq k_1^2$. 
\end{lem}
\pf Since $ab^{-1}=ba^{-1}$, it holds that $b^{-1}a=a^{-1}b$. 
Hence 
\begin{align}\label{ab_inverse}
	(k_0a+k_1b)(k_0a^{-1}-k_1b^{-1})=(k_0a^{-1}-k_1b^{-1})(k_0a+k_1b)=(k_0^2-k_1^2)I.
\end{align}
If $k_0^2\neq k_1^2$, then \eqref{ab_inverse} gives that 
\begin{align*}
	(k_0a+k_1b)^{-1}=\frac{k_0a^{-1}-k_1b^{-1}}{k_0^2-k_1^2}.
\end{align*}
If $k_0^2=k_1^2$, suppose, to the contrary, that $k_0a+k_1b$ is invertible. By \eqref{ab_inverse}, we have that
\begin{align*}
	k_0a^{-1}-k_1b^{-1}=(k_0a+k_1b)^{-1}(k_0^2-k_1^2)I=O.
\end{align*}
Hence 
\begin{align*}
	k_0b-k_1a=a(k_0a^{-1}-k_1b^{-1})b=O.
\end{align*}
Since $k_0^2=k_1^2$, the above equation yields that $k_0(b-a)=O$ or $k_0(b+a)=O$. 
If $k_0=0$, then $k_1=0$ and $k_0a+k_1b$ is not invertible. If $k_0\neq 0$, then it holds that $a=b$ or $a=-b$, contradicting to the assumption. Summarizing these cases shows that $k_0a+k_1b$ is not invertible when $k_0^2=k_1^2$, finishing the proof. 
\zb\\

Unlike the preceding scalar multiple case, for each of the three cubic maps below, the preimage of the projective spectrum under the map strictly contains the spectrum
itself. More precisely, this preimage is the union of the spectrum and a common exceptional set
\begin{align*}
	E=\{(z_0,z_1,z_2)\in\mathbb{C}^3:z_1^2=z_2^2\}.
\end{align*}
We first establish this for the operator tuples $A_{775}$, $A_{783}$ and $A_{1227}$.

\begin{prop}\label{775_783_1227}
	The operator tuples $A_{775}$, $A_{783}$ and $A_{1227}$ admit a common spectral dynamical map $F_5$ defined by
	\begin{align*}
		F_5(z)=((z_2^2-z_0^2-z_1^2)z_2,(z_2^2-z_1^2)z_1,z_0^2z_1),
	\end{align*}	
	where $z=(z_0,z_1,z_2)\in\mathbb{C}^3$. This map is induced by $S^{(775)}_{11}(z)$ for $A_{775}$; $S^{(783)}_{11}(z)$ for $A_{783}$ and $S^{(1227)}_{22}(z)$ for $A_{1227}$.
	Moreover, $F_5^{-1}(P(A_n))=P(A_n)\cup E$ for every $n\in\{775,783,1227\}$.
\end{prop}
\pf
We first focus on $A_{775}$. According to \eqref{n_s_relation}, $\mathbf{a}_{775}=\sigma(\mathbf{a}_{775},\mathbf{a}_{775})$, $\mathbf{b}_{775}=(\mathbf{c}_{775},\mathbf{b}_{775})$ and $\mathbf{c}_{775}=(\mathbf{a}_{775},\mathbf{a}_{775})$. Thus 
\begin{align}\label{mat_775}
	WA_{775}(z)W^*=\left(\begin{matrix}
		z_1c_{775}+z_2a_{775} & z_0a_{775}\\ z_0a_{775} & z_1b_{775}+z_2a_{775}
	\end{matrix}\right).
\end{align} 

By \cite{BGK2}, it holds that $\mathbf{a}_{775}\mathbf{c}_{775}=\mathbf{c}_{775}\mathbf{a}_{775}$ and $\mathbf{a}_{775}^2=\mathbf{c}_{775}^2=\mathbf{e}$. Hence $a_{775}c_{775}=c_{775}a_{775}$ and $a_{775}^2=c_{775}^2=I$. One also notes that $a_{775}\neq c_{775}$ and $a_{775}\neq -c_{775}$. 
Therefore, applying Lemma \ref{linear_inverse} to $a_{775}$ and $c_{775}$ gives that $M^{(775)}_{11}(z)$ is invertible if and only if $z_1^2\neq z_2^2$, in which case 
\begin{align*}
	S^{(775)}_{11}(z)&=z_1b_{775}+z_2a_{775}-(z_0a_{775})\frac{z_1c_{775}-z_2a_{775}}{z_1^2-z_2^2}(z_0a_{775})\\
	&=\frac{(z_1^2-z_2^2)z_1b_{775}+(z_0^2+z_1^2-z_2^2)z_2a_{775}-z_0^2z_1c_{775}}{z_1^2-z_2^2},
\end{align*}
yielding the map $F_5$. 

We now show that $F_5^{-1}(P(A_{775}))=P(A_{775})\cup E$. 
If $z\not\in E$, then $A_{775}(z)$ is invertible if and only if $(z_2^2-z_1^2)S^{(775)}_{11}(z)=A_{775}(F_5(z))$ is invertible. Thus $F_5^{-1}(P(A_{775}))\setminus E=P(A_{775})\setminus E$. If $z\in E$, then $A_{775}(F_5(z))=z_0^2(z_1c_{775}-z_2a_{775})$. By Lemma \ref{linear_inverse}, $z_1c_{775}-z_2a_{775}$ is not invertible. Hence $F_5(z)\in P(A_{775})$ and $E\subseteq F_5^{-1}(P(A_{775}))$. Combining the two cases gives that $F_5^{-1}(P(A_{775}))=F_5^{-1}(P(A_{775}))\cup E=P(A_{775})\cup E$.

For $\mathcal{A}_{783}$, by \cite{BGK2}, it holds that $\mathbf{a}_{783}\mathbf{c}_{783}=\mathbf{c}_{783}\mathbf{a}_{783}$ and $\mathbf{a}_{783}^2=\mathbf{c}_{783}^2=\mathbf{e}$. 
For $\mathcal{A}_{1227}$, one verifies that $\mathbf{a}_{1227}\mathbf{c}_{1227}^{-1}=\mathbf{c}_{1227}\mathbf{a}_{1227}^{-1}$. So the proofs for $A_{783}$ and $A_{1227}$ are similar to that for $A_{775}$.
\zb\\

The next proposition gives that $A_{861}$, $A_{932}$ and $A_{936}$ admit a common spectral dynamical map $F_6$. 
According to \cite{BGK2}, $\mathcal{A}_{932}^G$ and $\mathcal{A}_{936}^G$ are both isomorphic to $D_{\infty}$. 
\begin{prop}\label{861_932_936}
	The operator tuples $A_{861}$, $A_{932}$ and $A_{936}$ admit a common spectral dynamical map $F_6$ defined by
	\begin{align*}
		F_6(z)=((z_1^2-z_2^2)z_2,(z_1^2-z_0^2-z_2^2)z_1,z_0^2z_2),
	\end{align*}	
	where $z=(z_0,z_1,z_2)\in\mathbb{C}^3$. This map is induced by $S^{(861)}_{11}(z)$ for $A_{861}$; $S^{(932)}_{11}(z)$ for $A_{932}$; and $S^{(936)}_{11}(z)$ for $A_{936}$.
	Moreover, $F_6^{-1}(P(A_n))=P(A_n)\cup E$ for every $n\in\{861,932,936\}$.
\end{prop}
The proof is similar to that of Proposition \ref{775_783_1227}. Thus we omit it. 

The final proposition in this section concerns $A_{928}$, $A_{932}$ and $A_{1145}$. According to \cite{BGK2}, $\mathcal{A}_{928}^G$ is isomorphic to $D_{\infty}$. Moreover, the automaton $\mathcal{A}_{932}$ is equivalent to $\mathcal{A}_{2026}$, which was studied in \cite{GoY,GrY,Ya2,Ya3}. The spectral dynamical map in these references is conjugate to $F_7$ by the transposition of the first two coordinates. 
\begin{prop}\label{928_932}
	The operator tuples $A_{928}$, $A_{932}$ and $A_{1145}$ admit a common spectral dynamical map $F_7$ defined by
	\begin{align*}
		F_7(z)=(z_0^2z_2,(z_1^2-z_0^2-z_2^2)z_1,(z_1^2-z_2^2)z_2),
	\end{align*}	
	where $z=(z_0,z_1,z_2)\in\mathbb{C}^3$. This map is induced by $S^{(928)}_{22}(z)$ for $A_{928}$; $S^{(932)}_{22}(z)$ for $A_{932}$ and $S^{(1145)}_{22}(z)$ for $A_{1145}$.
	Moreover, $F_7^{-1}(P(A_n))=P(A_n)\cup E$ for every $n\in\{928,932,1145\}$.
\end{prop}
The proof is analogous to that of Proposition \ref{775_783_1227}.

\begin{rem}
	For any $n\in\{775,783,861,928,932,936,1145,1227\}$, it holds that $P(A_n)\cup E$ is strictly larger than $P(A_n)$. In fact, $(3,1,1)\in E$ but $A_n(3,1,1)=3a_n+b_n+c_n$ is invertible since $a_n$, $b_n$, $c_n$ are unitary and $3I+a_n^{-1}b_n+a_n^{-1}c_n$ is invertible. 
\end{rem}

To sum up, the seven propositions cover all $A_n$ with $n\in N_1$. Therefore, Theorem \ref{thm_cons_sdm} is proved. By the explicit formulas, one verifies that 
$F_1,\ldots,F_7$ are pairwise non-conjugate by coordinate permutations.

\section{Completion of the classification}\label{sec_no_sdm}
In this section, we complete the classification in two steps. First, we show that none of the remaining $74$ representative tuples admits a spectral dynamical map. Second, we prove that the seven maps constructed in Section \ref{sec_cons_sdm} exhaust all possibilities of spectral dynamical maps induced by Schur complements for some $A_n$ with $n\in N$ up to nonzero scalar multiplication.

The first step is accomplished by the following theorem.
\begin{thm}\label{thm_no_sdm}
	For each $n\in N\setminus N_1$, the tuple $A_n$ admits no spectral dynamical map induced by a Schur complement.
\end{thm}

Theorem \ref{thm_no_sdm} is divided into Propositions \ref{no_sdm_prop} and \ref{de_sdm_prop}. Proposition \ref{no_sdm_prop} treats $51$ representative tuples, for which no associated Schur complement can be expressed as a linear combination of state operators. Proposition \ref{de_sdm_prop} treats the remaining $23$ representative tuples. For each of these, at least one Schur complement can be
expressed as a linear combination, but in every such linear combination, at least one coefficient is identically zero.

To determine whether such a representation exists, we introduce the method of operator recursions. Recall that we have defined $\mathcal{H} =L^2(\partial T,\mu)$, where $T$ is the regular rooted binary tree and $\mu$ is the uniform Bernoulli measure on $\partial T$. 
For an integer $k\ge 0$, let $\mathcal{H}_{k}=\mathrm{span}\left\{\chi_w : w\in \left\{0,1\right\}^k\right\}$, where $\chi_w$ is the characteristic function of $\partial T_w$. Then, $\mathcal{H}_{k}$ is a subspace of $\mathcal{H}$ and $\mathrm{dim}\mathcal{H}_{k}=2^k$. Since for every $w\in \left\{0,1\right\}^k$ and $k\ge 1$, $\chi_w$ is of the form $\chi_{0v}$ or $\chi_{1v}$ for some $v\in \{0,1\}^{k-1}$, there exists a natural isomorphism between $\mathcal{H}_{k}$ and $\mathcal{H}_{k-1}\oplus \mathcal{H}_{k-1}$. 

Note that for each $n\in\{1,\dots,5832\}$ and each $k\ge 0$, $\mathcal{H}_{k}$ is invariant under $a_n$, $b_n$ and $c_n$. 
Since $\mathcal{H}_{k}$ is finite dimensional, $a_n|_{\mathcal{H}_{k}}$, $b_n|_{\mathcal{H}_{k}}$ and $c_n|_{\mathcal{H}_{k}}$ are all matrices. According to \eqref{abc_auto}, we can arrange the order of the basis of $\mathcal{H}_{k}$ appropriately such that 
\begin{align*}
	&a_n|_{\mathcal{H}_{k}}=\left(\begin{matrix}
		O &I_{k-1}\\I_{k-1} &O
	\end{matrix}\right)^{s_{n,a}}\left(\begin{matrix}
		\rho(\mathbf{a}_{n,0})|_{\mathcal{H}_{k-1}} &O\\O &\rho(\mathbf{a}_{n,1})|_{\mathcal{H}_{k-1}}
	\end{matrix}\right),\\
	&b_n|_{\mathcal{H}_{k}}=\left(\begin{matrix}
		O &I_{k-1}\\I_{k-1} &O
	\end{matrix}\right)^{s_{n,b}}\left(\begin{matrix}
		\rho(\mathbf{b}_{n,0})|_{\mathcal{H}_{k-1}} &O\\O &\rho(\mathbf{b}_{n,1})|_{\mathcal{H}_{k-1}}
	\end{matrix}\right),\\
	&c_n|_{\mathcal{H}_{k}}=\left(\begin{matrix}
		O &I_{k-1}\\I_{k-1} &O
	\end{matrix}\right)^{s_{n,c}}\left(\begin{matrix}
		\rho(\mathbf{c}_{n,0})|_{\mathcal{H}_{k-1}} &O\\O &\rho(\mathbf{c}_{n,1})|_{\mathcal{H}_{k-1}}
	\end{matrix}\right)
\end{align*}
for $k\geq 1$, where $I_{k-1}$ is the identity matrix of order $2^{k-1}$. Thus, for any $k$, $a_n|_{\mathcal{H}_{k}}$, $b_n|_{\mathcal{H}_{k}}$ and $c_n|_{\mathcal{H}_{k}}$ are all unitary matrices. 

For the rest of this section, set $w=(2,3,5)\in\mathbb{C}^3$.
Since $a_n$, $b_n$ and $c_n$ are unitary, the equation \eqref{matrix_An} gives that $M^{(n)}_{ij}(w)$ is invertible for any $i,j\in\{1,2\}$. Hence $S^{(n)}_{ij}(w)$ is well-defined. It is clear that $S^{(n)}_{ij}(w)|_{\mathcal{H}_{k}}$ is a $2^k\times 2^k$ matrix and coincides with the Schur complement of the matrix $2a_n|_{\mathcal{H}_{k+1}}+3b_n|_{\mathcal{H}_{k+1}}+5c_n|_{\mathcal{H}_{k+1}}$ at the same position. 

Let
\begin{align*}
	N_2=\{&
	743,\;744,\;752,\;753,\;768,\;771,\;776,\;777,\;779,\;780,\;803,\;807,\;838,\;840,\;842,\\&
	843,\;846,\;849,\;856,\;857,\;858,\;860,\;864,\;866,\;869,\;870,\;874,\;876,\;882,\;883,\\&
	884,\;885,\;887,\;888,\;891,\;923,\;924,\;929,\;930,\;933,\;937,\;938,\;941,\;955,\;956,\\&
	959,\;960,\;963,\;964,\;965,\;968\},
\end{align*} 
which is a subset of $N\setminus N_1$ containing $51$ elements. We first use the operator recursion method and $w$ to show that for each $A_n$ with $n\in N_2$, $A_n$ admits no spectral dynamical map. 

\begin{prop}\label{no_sdm_prop}
	For any $n\in N_2$, $A_n$ admits no spectral dynamical map induced by a Schur complement.
\end{prop}
\pf
Fix $n\in N_2$ and a pivot position $(i,j)$ with $i,j\in\{1,2\}$.
If $S^{(n)}_{ij}$ induces a spectral dynamical map of $A_n$, then
\eqref{linear_sabc} yields
\begin{align*}
	S^{(n)}_{ij}(w)\in \mathrm{span}\{a_n,b_n,c_n\}.
\end{align*}
Hence 
\begin{align}\label{span_cond}
	S^{(n)}_{ij}(w)|_{\mathcal{H}_{k}}\in \mathrm{span}\{a_n|_{\mathcal{H}_{k}},b_n|_{\mathcal{H}_{k}},c_n|_{\mathcal{H}_{k}}\}
\end{align}
for any $k\ge 1$. It follows that if \eqref{span_cond} fails for some $k\ge 1$, then $A_n$ admits no spectral dynamical map induced by $S^{(n)}_{ij}(z)$. 

For every $n\in N_2$, direct computation yields that when $k=4$, 
\eqref{span_cond} fails at all four pivot positions. Hence for $A_n$, none of the four Schur complements induces a spectral dynamical map. The proof is finished. 
\zb

\begin{rem}\label{coef_unique}
	Direct verification yields that for any $n\in N$, $a_n|_{\mathcal{H}_{2}}$, $b_n|_{\mathcal{H}_{2}}$, $c_n|_{\mathcal{H}_{2}}$ are linearly independent. Hence $a_n$, $b_n$ and $c_n$ themselves are linearly independent. It follows that if $S^{(n)}_{ij}(z)$ with $i,j\in\{1,2\}$ can be expressed as a linear combination of $a_n$, $b_n$ and $c_n$, then the coefficient functions are unique. 
\end{rem}

To finish the proof of Theorem \ref{thm_no_sdm}, it remains to consider $A_n$ with $n\in N\setminus(N_1\cup N_2)$. 
Denote $N\setminus(N_1\cup N_2)$ by $N_3$. Obviously, 
\begin{align*}
N_3=\{&
739,\;740,\;747,\;748,\;750,\;756,\;766,\;770,\;774,\;802,\;806,\;810,\\&
839,\;847,\;848,\;851,\;855,\;875,\;879,\;939,\;942,\;966,\;972\},
\end{align*}
which contains $23$ elements. 
For each $n\in N_3$, \eqref{span_cond} holds when $k=4$ for at least one pivot position $(i,j)$ with $i,j\in\{1,2\}$. For such $i,j$, direct verification yields that $S^{(n)}_{ij}(z)$ can be expressed as a linear combination of $a_n$, $b_n$ and $c_n$, but the representation has at least one coefficient which is identically zero. This leads to the following proposition. 

\begin{prop}\label{de_sdm_prop}
	For any $n\in N_3$, $A_n$ admits no spectral dynamical map induced by a Schur complement.
\end{prop}
\pf We take $A_{747}$ as an example. Computation gives that when $k=4$, \eqref{span_cond} holds if and only if $(i,j)=(2,2)$. Set $z=(z_0,z_1,z_2)\in\mathbb{C}^3$. By an argument similar to that of Proposition \ref{no_sdm_prop}, it suffices to show that $S^{(747)}_{22}(z)$ does not induce a spectral dynamical map. 

According to \eqref{n_s_relation}, $\mathbf{a}_{747}=\sigma(\mathbf{c}_{747},\mathbf{c}_{747})$, $\mathbf{b}_{747}=(\mathbf{b}_{747},\mathbf{a}_{747})$ and $\mathbf{c}_{747}=(\mathbf{a}_{747},\mathbf{a}_{747})$. Thus
\begin{align}\label{mat_747}
	WA_{747}(z)W^*=\left(\begin{matrix}
		z_1b_{747}+z_2a_{747} & z_0c_{747}\\ z_0c_{747} & (z_1+z_2)a_{747}
	\end{matrix}\right).
\end{align} 
When $M^{(747)}_{22}(z)$ is invertible, $z_1+z_2\neq 0$ and 
\begin{align*}
	S^{(747)}_{22}(z)=z_1b_{747}+z_2a_{747}-(z_0c_{747})\frac{a_{747}^{-1}}{z_1+z_2}(z_0c_{747}).
\end{align*}
By \cite{BGK2}, it holds that $\mathbf{a}_{747}^2=\mathbf{c}_{747}^2=\mathbf{e}$ and $\mathbf{a}_{747}\mathbf{c}_{747}=\mathbf{c}_{747}\mathbf{a}_{747}$. Hence $a_{747}^2=c_{747}^2=I$, $a_{747}c_{747}=c_{747}a_{747}$, and therefore
\begin{align*}
	S^{(747)}_{22}(z)=\frac{((z_1+z_2)z_2-z_0^2)a_{747}+(z_1+z_2)z_1b_{747}}{z_1+z_2}.
\end{align*}
The coefficient of $c_{747}$ is identically zero on the right side. Since Remark \ref{coef_unique} indicates that the coefficients are unique, $A_{747}$ admits no spectral dynamical map. 

For the other $n\in N_3$, the proof is similar. Table \ref{tab_N3_schur} summarizes the computation for all $n\in N_3$. For each entry marked with a dash, \eqref{span_cond} fails when $k=4$. For the entries marked with $b_n$ or $c_n$, the associated Schur complement $S^{(n)}_{ij}(z)$ can be expressed as a linear combination of $a_n$, $b_n$ and $c_n$ with the coefficient of the indicated operator identically zero. By an argument similar to that of Proposition \ref{no_sdm_prop} and Remark \ref{coef_unique}, the proposition holds. 

\begin{table}[htbp]
  \centering
  \caption{Computation for all $n\in N_3$.}
  \label{tab_N3_schur}
  \small
  \setlength{\tabcolsep}{4pt}
  \begin{tabular}[t]{@{}ccccc@{}}
    \hline
    & \multicolumn{4}{c@{}}{Pivot position $(i,j)$} \\
    \cline{2-5}
    $n$ & $(1,1)$ & $(1,2)$ & $(2,1)$ & $(2,2)$ \\
    \hline
    739 & --- & $c_n$ & $c_n$ & $c_n$ \\
    740 & $c_n$ & $c_n$ & $c_n$ & $c_n$ \\
    747 & --- & --- & --- & $c_n$ \\
    748 & $b_n$ & $b_n$ & $b_n$ & $b_n$ \\
    750 & --- & $b_n$ & --- & $b_n$ \\
    756 & $b_n$ & $b_n$ & $b_n$ & $b_n$ \\
    766 & $c_n$ & $c_n$ & $c_n$ & $c_n$ \\
    770 & $c_n$ & $c_n$ & $c_n$ & $c_n$ \\
    774 & $c_n$ & --- & --- & $c_n$ \\
    802 & $b_n$ & $b_n$ & $b_n$ & $b_n$ \\
    806 & $b_n$ & --- & --- & $b_n$ \\
    810 & $b_n$ & $b_n$ & $b_n$ & $b_n$ \\
    \hline
  \end{tabular}%
  \hspace{2em}%
  \begin{tabular}[t]{@{}ccccc@{}}
    \hline
    & \multicolumn{4}{c@{}}{Pivot position $(i,j)$} \\
    \cline{2-5}
    $n$ & $(1,1)$ & $(1,2)$ & $(2,1)$ & $(2,2)$ \\
    \hline
    839 & $c_n$ & $c_n$ & $c_n$ & $c_n$ \\
    847 & $c_n$ & $c_n$ & $c_n$ & $c_n$ \\
    848 & $c_n$ & --- & $c_n$ & --- \\
    851 & $c_n$ & $c_n$ & $c_n$ & $c_n$ \\
    855 & $c_n$ & --- & --- & --- \\
    875 & $b_n$ & --- & $b_n$ & --- \\
    879 & $b_n$ & $b_n$ & --- & --- \\
    939 & $c_n$ & --- & $c_n$ & --- \\
    942 & $c_n$ & --- & $c_n$ & --- \\
    966 & $b_n$ & $b_n$ & $b_n$ & $b_n$ \\
    972 & $b_n$ & $b_n$ & $b_n$ & --- \\
     &  &  &  &  \\
    \hline
  \end{tabular}
\end{table}
\zb\\ 

Theorem~\ref{thm_no_sdm} follows from Propositions~\ref{no_sdm_prop} and~\ref{de_sdm_prop}.

For each $n\in N_1$, we now apply the test from the proof of Proposition \ref{no_sdm_prop} to the Schur complements not listed for $A_n$ in Section \ref{sec_cons_sdm}. For each of these Schur complements, \eqref{span_cond} fails for $k=4$. Thus none of them can be expressed as a linear combination of $a_n$, $b_n$ and $c_n$. Moreover, by Remark \ref{coef_unique}, each listed Schur complement determines a spectral dynamical map up to nonzero scalar multiplication. Combining the discussion above with Theorem \ref{thm_no_sdm} proves the following theorem.

\begin{thm}\label{all_sdm}
	Every spectral dynamical map induced by a Schur complement for some $A_n$ with $n\in N$ is a nonzero scalar multiple of one of $F_1,\ldots,F_7$.
\end{thm}

\section{Conclusions and Further Directions}\label{con_fur}
Our main result is a complete classification of the spectral dynamical maps induced by Schur complements of Koopman pencils for $(3,2)$-automata in the non-degenerate setting. Up to conjugacy by coordinate permutations and multiplication by a nonzero constant, exactly seven maps occur, namely $F_1,\ldots,F_7$. Among the $5832$  automata, those whose three states induce pairwise distinct automorphisms form $92$ equivalence classes. We choose one representative automaton from each class and determine whether its Koopman operator tuple admits a spectral dynamical map. We find that $17$ of the representative tuples each admit exactly one map, one admits exactly two, and the remaining $74$ admit none. 


Each of the seven maps preserves the projective spectrum of the corresponding tuple. For the quadratic maps $F_1,\ldots,F_4$, the inverse image of the projective spectrum is the projective spectrum itself. For the cubic maps $F_5,F_6,F_7$, this preimage is the union of the spectrum and a common exceptional set $E=\{(z_0,z_1,z_2)\in\mathbb{C}^3:z_1^2=z_2^2\}$, which is strictly larger than the spectrum itself. 

The dynamics of these maps deserves further research. To be more precise, we are interested in how the Julia and Fatou sets of each spectral dynamical map on $\mathbb P^2$ relate to the projective spectrum and the projective resolvent set of the corresponding operator tuple, respectively. By comparing the results obtained for each of the seven maps, we hope to identify their common dynamical properties and uncover inherent connections between these properties and the projective spectrum.\\

\noindent\textbf{Acknowledgments.} The work in this paper is partially supported by the National Natural Science Foundation of China Grant No. 12271090, Jiangsu Provincial Scientific Research Center of Applied Mathematics Grant No. BK20233002.\\

\noindent\textbf{Data Availability.} Data sharing is not applicable to this article as no datasets were generated or analyzed during the current study.\\

\noindent\textbf{Conflict of interest.} On behalf of all authors, the corresponding author states that there is no conflict of interest.\\

\noindent\textbf{AI Use Disclosure.}
The proof of Proposition \ref{no_sdm_prop} is based on a suggestion from GPT 6.0 Astra. The authors carried out the remainder of the research and take full responsibility for the final manuscript, including all mathematical arguments and conclusions.

\vspace{5mm}
\end{document}